\documentclass[reqno]{amsart}

\usepackage{a4}   
\usepackage{amsmath,amssymb,amsthm,mathrsfs,textcomp}   
\usepackage{amsfonts}
\usepackage{mathtools}   
\usepackage{wasysym}   
\usepackage{csquotes}   
\usepackage{marvosym}
\usepackage{cleveref}

\newtheorem{thm}{Theorem}

\newtheorem{lem}{Lemma}
\newtheorem{prop}{Proposition}
\newtheorem{cor}{Corollary}
\theoremstyle{remark}

\newtheorem*{examples_plain}{Examples}

\newtheorem*{rmks_plain}{Remarks}

\newcommand{\R}{\mathbb{R}}
\newcommand{\C}{\mathbb{C}}
\newcommand{\D}{\mathbb{D}}

\newcommand{\coloneqq}{\mathrel{\mathop:}=}
\newcommand{\eqqcolon}{=\mathrel{\mathop:}}

\DeclareMathOperator{\RE}{Re}

\DeclareMathOperator{\DIST}{dist}

\DeclareMathOperator{\arcosh}{arcosh}

\DeclareMathOperator{\SPAN}{span}

\makeatletter
\def\moverlay{\mathpalette\mov@rlay}
\def\mov@rlay#1#2{\leavevmode\vtop{%
   \baselineskip\z@skip \lineskiplimit-\maxdimen
   \ialign{\hfil$\m@th#1##$\hfil\cr#2\crcr}}}
\newcommand{\charfusion}[3][\mathord]{
    #1{\ifx#1\mathop\vphantom{#2}\fi
        \mathpalette\mov@rlay{#2\cr#3}
      }
    \ifx#1\mathop\expandafter\displaylimits\fi}
\makeatother

\makeatletter
\let\save@mathaccent\mathaccent
\newcommand*\if@single[3]{%
  \setbox0\hbox{${\mathaccent"0362{#1}}^H$}%
  \setbox2\hbox{${\mathaccent"0362{\kern0pt#1}}^H$}%
  \ifdim\ht0=\ht2 #3\else #2\fi
  }
\newcommand*\rel@kern[1]{\kern#1\dimexpr\macc@kerna}
\newcommand*\widebar[1]{\@ifnextchar^{{\wide@bar{#1}{0}}}{\wide@bar{#1}{1}}}
\newcommand*\wide@bar[2]{\if@single{#1}{\wide@bar@{#1}{#2}{1}}{\wide@bar@{#1}{#2}{2}}}
\newcommand*\wide@bar@[3]{%
  \begingroup
  \def\mathaccent##1##2{%
    \let\mathaccent\save@mathaccent
    \if#32 \let\macc@nucleus\first@char \fi
    \setbox\z@\hbox{$\macc@style{\macc@nucleus}_{}$}%
    \setbox\tw@\hbox{$\macc@style{\macc@nucleus}{}_{}$}%
    \dimen@\wd\tw@
    \advance\dimen@-\wd\z@
    \divide\dimen@ 3
    \@tempdima\wd\tw@
    \advance\@tempdima-\scriptspace
    \divide\@tempdima 10
    \advance\dimen@-\@tempdima
    \ifdim\dimen@>\z@ \dimen@0pt\fi
    \rel@kern{0.6}\kern-\dimen@
    \if#31
      \overline{\rel@kern{-0.6}\kern\dimen@\macc@nucleus\rel@kern{0.4}\kern\dimen@}%
      \advance\dimen@0.4\dimexpr\macc@kerna
      \let\final@kern#2%
      \ifdim\dimen@<\z@ \let\final@kern1\fi
      \if\final@kern1 \kern-\dimen@\fi
    \else
      \overline{\rel@kern{-0.6}\kern\dimen@#1}%
    \fi
  }%
  \macc@depth\@ne
  \let\math@bgroup\@empty \let\math@egroup\macc@set@skewchar
  \mathsurround\z@ \frozen@everymath{\mathgroup\macc@group\relax}%
  \macc@set@skewchar\relax
  \let\mathaccentV\macc@nested@a
  \if#31
    \macc@nested@a\relax111{#1}%
  \else
    \def\gobble@till@marker##1\endmarker{}%
    \futurelet\first@char\gobble@till@marker#1\endmarker
    \ifcat\noexpand\first@char A\else
      \def\first@char{}%
    \fi
    \macc@nested@a\relax111{\first@char}%
  \fi
  \endgroup
}
\makeatother

\makeatletter
\renewcommand*\env@matrix[1][*\c@MaxMatrixCols c]{%
  \hskip -\arraycolsep
  \let\@ifnextchar\new@ifnextchar
  \array{#1}}
\makeatother

\def\clap#1{\hbox to 0pt{\hss#1\hss}}

\begin{document}
\title[Generalized Oka lemma]{A generalized Oka lemma and hyperconvexity of subgraphs}
\author{Tobias Harz}
\address{Bergische Universität Wuppertal, Wuppertal, Germany}
\email{harz@math.uni-wuppertal.de}

\subjclass[2020]{Primary 32U05, 32U10; Secondary 32T35, 32F17.}
\keywords{Oka's lemma, Hartogs radius, hyperconvexity}
\begin{abstract}
We introduce a generalization of the Hartogs radius based on sublevel sets of suitable superharmonic functions and establish a corresponding generalization of Oka's lemma. 
As an application, we characterize local hyperconvexity of pseudoconvex subgraphs in terms of the boundary behavior of the usual Hartogs radius in the graphing direction. 
\end{abstract}
\maketitle

\section{Introduction}
Oka's lemma, which asserts the plurisubharmonicity of the negative logarithm of the Hartogs radius on pseudoconvex domains, is one of the fundamental results in several complex variables. 
In this note, we establish a generalization of Oka's lemma by replacing the discs occurring in the definition of the Hartogs radius by the sublevel sets of suitable functions on the complex plane.

As an application of the generalized Oka lemma, we obtain a characterization of local hyperconvexity of pseudoconvex subgraphs. 
In particular, we recover the recent result on local hyperconvexity of pseudoconvex domains with continuous boundary (see \cite{WangYang26}, \cite{Harz26}).

\section{A generalized Oka lemma}
\noindent Consider the family of functions
\begin{align*}
\mathcal{G} \coloneqq \Big\{G \colon \C \to [-\infty,\infty) : \begin{minipage}{.53\textwidth} \centering $G$ is lower semicontinuous, $G(w) \to \infty$ as $|w| \to \infty$ \\  $G$ is superharmonic on $\{G > \textstyle\inf_\C G\}$\end{minipage}\Big\}.
\end{align*}
For every $G \in \mathcal{G}$, write $c_G \coloneqq e^{\inf_\C G} \in [0,\infty)$, and for every $s \ge c_G$ define compact sets
\begin{align*} 
 \mathcal{D}^G_s \coloneqq \{w \in \C : e^{G(w)} \le s\},\qquad
  K_G \coloneqq  \{e^G = c_G\} = \mathcal{D}^G_{c_G} = \bigcap_{s>c_G}\mathcal{D}_s^G.
\end{align*}
If $\Omega \subset \C^n$ is open, then for every $G \in \mathcal{G}$ and $Y \in \C^n \setminus \{0\}$, let 
$$
 \Omega_Y^G \coloneqq \{q \in \Omega : q +K_GY \subset \Omega\}.
$$
Moreover, define 
$$
 R_\Omega^G(\,\cdot\,,Y) \colon \Omega_Y^G \to (c_G,\infty], \quad R_\Omega^G(q,Y) \coloneqq \sup \{s > c_G : q + \mathcal{D}_s^GY \subset \Omega\},
$$
Note that $\Omega_Y^G$ is open and that $R_\Omega^G(\,\cdot\,,Y)$ is lower semicontinuous. 
\begin{examples_plain}
\noindent (1) If $G(w) = \log|w|$, then $c_G = 0$, $K_G = \{0\}$ and $\mathcal{D}_s^G = \widebar{\D}(0,s)$. Thus $\Omega_Y^G = \Omega$, and $R_\Omega^G(\,\cdot\,,Y)=R_\Omega(\,\cdot\,,Y) \coloneqq \sup\{r>0:q+r\widebar\D Y \subset \Omega\}$ is the usual Hartogs radius of $\Omega$.

\noindent (2) If $G(w) = \arcosh\big(\frac{|w|+|w+4i|}{4}\big)$, then $c_G=1$, $K_G = i[-4,0]$, and 
\begin{align} \label{E:ellipse}
\mathcal{D}_s^G = \{w \in \C : |w| + |w+4i| \le 2(s+s^{-1})\}. 
\end{align}
For $s>1$, this is the filled ellipse with foci at $-4i$ and $0$ and semi-axes $s+s^{-1} > s-s^{-1}$. If
$$
 \Omega = \{(z,w) \in G \times \R_v : v < F(z,u)\},\quad w = u+iv,
$$
for some lower semicontinuous $F \colon G \to \R_v$, $G \subset \C^{n-1} \times \R_u$ open, then $\Omega_{\mathbf{e}_w}^G = \Omega$.
\end{examples_plain}

\begin{thm}  \label{T:Oka}
Let $\Omega \subset \C^n$ be pseudoconvex. Then, for every $G \in \mathcal{G}$ and every $Y \in \C^n \setminus \{0\}$, the function $-\log R_\Omega^G(\,\cdot\,,Y)$ is plurisubharmonic on $\Omega_Y^G$.
\end{thm}
\begin{proof}
Fix $a \in \Omega_Y^G$ and $X,Y \in \C^n \setminus \{0\}$, and set $u(z) \coloneqq \log R_\Omega^G(a+zX,Y)$. It suffices to consider the intersection of $\Omega$ with the complex affine space $a + \SPAN_\C\{X,Y\}$, and thus the cases $n=1,2$.

\noindent (i) $n=1$: We may assume that $Y=1$; otherwise, consider $G'(w) \coloneqq G(\frac{w}{Y})$. Note that $R_\Omega^G(z,1) = \inf_{\Omega^\complement} e^{G(\zeta-z)}$. If $z \in \Omega_1^G$ and $\zeta-z \in K_G$, then $\zeta = z + (\zeta - z) \in z+K_G \subset \Omega$. Thus $\zeta-z \notin K_G$ whenever $z \in \Omega_1^G$ and $\zeta \in \Omega^\complement$, and since $G$ is superharmonic outside $K_G$, it follows that $\log R_\Omega^G(\,\cdot\,,1)$ is superharmonic.

\noindent (ii) $n=2$: If $X$ and $Y$ are linearly dependent, then the claim follows from (i). Otherwise, after an affine coordinate change, we may assume that $X=\mathbf{e}_1$, $Y=\mathbf{e_2}$. Note that
$$
e^{u(z)} = R_\Omega^G(z\mathbf{e}_1,\mathbf{e}_2) = \inf_{\Omega^\complement \cap (\{z\} \times \C)} e^{G(w)} \quad\text{and thus}\quad u(z) \le G(w) \text{ for } (z,w) \in \Omega^\complement.
$$
Suppose that $u$ is not superharmonic. Then there exist an open set $D \subset\subset \C$ such that $\widebar{D} \times \{0\} \subset \Omega_{\mathbf{e}_2}^G$, a function $h$ harmonic on $D$ and continuous on $\widebar{D}$, and $z_0 \in D$ such that
$$
 h < u \text{ on } bD \quad\text{but}\quad h(z_0) > u(z_0).
$$
Note that $\widebar{D} \times \{0\} \subset \Omega_{\mathbf{e}_2}^G$ implies $\Omega^\complement \cap (D \times \C) \subset D \times (\C \setminus K_G) \eqqcolon V$, and that $\varphi(z,w) \coloneqq h(z)-G(w)$ is psh on $V$ and upper semicontinuous on $\widebar{D} \times (\C \setminus K_G)$.
By lower semicontinuity and the exhaustion property of $G$, there exists $w_0 \in \C$ with $(z_0,w_0) \in \Omega^\complement$ and $G(w_0)=u(z_0)$.
Thus
\begin{align*}
 \varphi(z,w) &= h(z)-G(w) < u(z)-G(w) \le 0 \quad\text{for all}\quad (z,w) \in \Omega^\complement \cap bV, \\
 \varphi(z_0,w_0) &= h(z_0)-G(w_0) = h(z_0)-u(z_0) > 0 \quad\text{for some}\quad (z_0,w_0) \in \Omega^\complement \cap V.
\end{align*}
Since $\varphi(z,w) \to -\infty$ as $|w| \to \infty$, uniformly in $z \in \widebar{D}$, the function $\varphi$ attains its maximum on $\Omega^\complement \cap \widebar{V}$ at a point in $V$. This contradicts the local maximum property of psh functions on $\Omega^\complement$.
\end{proof}
\begin{rmks_plain}
 (1) The last assertion is well-known (see \cite{Slodkowski81}), but for the reader's convenience we include a proof:
 There exists $p_0 \in \Omega^\complement \cap V$ such that $\varphi(p_0) = \max_{\Omega^\complement \cap \widebar{V}}\varphi$.
 After suitably shrinking $V$, we may assume that $V$ is bounded, that $\varphi$ is psh near $\widebar{V}$, and that $\varphi(p_0) > \max_{\Omega^\complement \cap bV}\varphi$.
 If $(\delta_k)_{k \ge k_0}$ is a Dirac sequence, then $\max_K(\varphi \ast \delta_k) \to \max_K\varphi$ for every compact set $K \subset V$, so we may assume that $\varphi$ is smooth, 
 and after replacing $\varphi$ with $\varphi + \varepsilon|\cdot|^2$ for $0 < \varepsilon \ll 1$ and suitably changing $p_0$, we may assume that $\varphi$ is strictly psh.
 Fix $a \in \C^n$ with $0<|a|\ll 1$ so small that $\varphi_t \coloneqq \varphi(\cdot+ta)$ is defined near $\widebar{V}$ 
 and $M(t) \coloneqq \max_{\Omega^\complement \cap \widebar{V}} \varphi_t > \max_{\Omega^\complement \cap bV} \varphi_t$ for every $t \in [0,1]$, 
 and such that $\varphi(p_0+a) > \varphi(p_0)$.
 Choose $0<\eta<M(1)-M(0)$, and let $T \in (0,1]$ be a maximum point of the function $t \mapsto M(t) - \eta t$.
 Fix $p \in \Omega^\complement \cap V$ such that $\varphi_T(p) = M(T)$. Then $t \mapsto \varphi(p+ta) -\eta t$ attains a maximum at $T$, 
 and thus $(d\varphi_T(p))(a) = \frac{d}{dt}\varphi(p+ta)|_{t=T} \ge \eta > 0$. In particular, the smooth strictly psh function $\varphi_T$ 
 attains its maximum on $\Omega^\complement \cap \widebar{V}$ at a noncritical point $p\in V$. 
 After further shrinking $V$ to a small ball centered at $p$ and performing a holomorphic change of coordinates near $p$, we may assume that $p=0$, $\varphi_T(p)=0$, and that 
 there exists a constant $c>0$ such that $\varphi_T(\zeta) \ge \RE \zeta_n + c|\zeta|^2$ for $\zeta \in V$.
 Then, for $0 < \delta \ll 1$, the discs $A_\tau \coloneqq \delta\D\mathbf{e}_1-i\tau\mathbf{e}_n$, $\tau \in [0,\tau_0]$, violate the continuity principle. 

 \noindent (2) \Cref{T:Oka} remains valid for lower semicontinuous functions $G \colon \Omega \times \C \to [-\infty,\infty)$ satisfying $G(q,w) \to \infty$ as $|w| \to \infty$ locally uniformly in $q$, provided that the multifunction $q \mapsto K_G(q)$ of fiberwise minimum sets is upper semicontinuous, and $G$ is plurisuperharmonic outside its graph. In particular, every analytic multifunction $K$ on $\Omega$ with nonempty compact values in $\C$ occurs as such a multifunction $K_G$ by taking $G(q,w) \coloneqq \log\DIST(w,K(q))$, which satisfies the above conditions by the classical Oka lemma.
\end{rmks_plain}

\section{Hyperconvexity of subgraphs}
An open set $\Omega\subset\C^n$ is called hyperconvex if it admits a negative continuous psh exhaustion function. We say that $\Omega$ is locally hyperconvex near $p\in b\Omega$ if there exists an open neighborhood $U$ of $p$ such that $\Omega\cap U$ is hyperconvex. Recall that $\Omega \subset\subset \C^n$ is hyperconvex if and only if it is locally hyperconvex (see Proposition 1.1 in \cite{KerzmanRosay81}). 
Moreover, hyperconvexity is equivalent to the existence of a negative, not necessarily continuous, psh exhaustion function (see Theorem 1.6 in \cite{Blocki96}).

\begin{thm} \label{T:graph}
Let $\Omega \subset \C^n$ be a pseudoconvex open set of the form
$$ 
\Omega \coloneqq \{(z,w) \in G \times \R_v : v < F(z,u)\}
$$
for a lower semicontinuous function $F \colon G \to \R_v$ on an open set $G \subset \C^{n-1} \times \R$. Let
$$
\Gamma_F \coloneqq \{(z,w) \in G \times \R_v : v = F(z,u)\}.
$$
Then the following conditions are equivalent:
\begin{enumerate}
 \item $\Omega$ is locally hyperconvex near every point of $b\Omega \cap (G \times \R_v)$.
 \item $\Omega$ is locally hyperconvex near every point of $\Gamma_F$.
 \item We have $\lim_{\Omega \ni q \to p} R_\Omega(q,\mathbf{e}_w) = 0$ for every $p \in b\Omega \cap (G \times \R_v)$.
 \item We have $\lim_{\Omega \ni q \to p} R_\Omega(q,\mathbf{e}_w) = 0$ for every $p \in \Gamma_F$.
\end{enumerate}
In particular, these conditions are satisfied if $F$ is continuous.
\end{thm}
\begin{proof}
If $F$ is continuous, then $\delta_v(z,w) \coloneqq F(z,u)-v$ is continuous on $G \times \R_v$ and satisfies $0 < R_\Omega(\cdot,\mathbf{e}_w) \le \delta_v$, so $(4)$ holds.
The implication (1) $\Rightarrow$ (2) is clear.

\noindent (2) $\Rightarrow$ (4): Fix $p \in \Gamma_F$. By assumption, there exist a neighborhood $U \subset \C^n$ of $p$ and a negative continuous psh exhaustion function $\varphi$ for $\Omega \cap U$. Suppose that there exists a sequence $\{q_j\}_{j=1}^\infty \subset \Omega$ such that $\lim_{j \to \infty} q_j = p$ and $\lim_{j \to \infty}R_\Omega(q_j,\mathbf{e}_w)>0$. Then there exists $r>0$ such that $q_j+r\widebar{\D}\mathbf{e}_w \subset \Omega \cap U$ for every $j \ge j_0$. Since $\varphi$ extends continuously to $b\Omega \cap U$, we get
$$
 0 > \frac{1}{2\pi}\int_{b\D}\varphi(p+re^{it}\mathbf{e}_w)dt = \lim_{j\to\infty} \frac{1}{2\pi}\int_{b\D}\varphi(q_j+re^{it}\mathbf{e}_w)dt \ge \lim_{j \to \infty}\varphi(q_j) \to \varphi(p) = 0. \text{\Lightning}
$$

\noindent (4) $\Rightarrow$ (3): Let $p \in b\Omega \cap (G \times \R_v)$, and let $\{q_j\}_{j=1}^\infty$ be a sequence in $\Omega$ such that $\lim q_j = p$. If $p \notin \Gamma_F$, then choose $t>0$ such that $p' \coloneqq p-it\mathbf{e}_w \in \Gamma_F$. Since $q_j-it\mathbf{e}_w$ converges to $p' \in \Gamma_F$, assumption (4) yields $R_\Omega(q_j,\mathbf{e}_w) \le R_\Omega(q_j-it\mathbf{e}_w,\mathbf{e}_w) \to 0$.

\noindent (3) $\Rightarrow$ (1): Let $G(w) = \arcosh\big(\frac{|w|+|w+4i|}{4}\big)$. Since $|w|+|w+4i| \le 2|w|+4$ and $2|w|+4 \le 2(s+s^{-1})$ iff $|w| \le s+s^{-1}-2$, it follows from \eqref{E:ellipse} that
$$
 \widebar\D(0,s+s^{-1}-2) \subset \mathcal{D}_s^G.
$$
Letting $s \nearrow R_\Omega^G(\,\cdot\,,\mathbf{e}_w)=e^{-\varphi}$, where $\varphi \coloneqq -\log R_\Omega^G(\,\cdot\,,\mathbf{e}_w)$,
this implies $R_\Omega(\cdot,\mathbf{e}_w) \ge e^{-\varphi}+e^{\varphi}-2$. Since $e^t + e^{-t}-2 = 2(\cosh t-1) \ge t^2$ for $t \in \R$,  we obtain that $\varphi \colon \Omega \to [-\infty,0)$ satisfies
\begin{align} \label{E:squarerootestimate}
 -\sqrt{R_\Omega(\,\cdot\,,\mathbf e_w)} \le \varphi < 0.
\end{align}
Since $\varphi$ is psh by \Cref{T:Oka}, the claim follows from the assumption on $R_\Omega(\,\cdot\,,\mathbf{e}_w)$.
\end{proof}
\begin{rmks_plain}
(1) Assume that $F$ is Hölder continuous with exponent $\alpha \in (0,1]$, i.e.\ there exists $M>0$ such that $|F(a)-F(b)| \le M|a-b|^\alpha$ for every $a,b \in G$. Then
\begin{align*}
 \delta_v \le M\delta^\alpha+\delta,\quad \delta(q) \coloneqq \DIST(q,\Gamma_F).
\end{align*}
If $\delta < 1$, then this implies $R_\Omega(\cdot,\mathbf{e}_w) \le \delta_v \le (M+1)\delta^\alpha$, and thus, by \eqref{E:squarerootestimate},
$$
 -\sqrt{M+1}\ \delta^{\alpha/2} \le \varphi < 0.
$$

\noindent (2) In the special case of a rigid pseudoconvex domain $\Omega = \{(z,w)\in D \times \C: v<F(z)\}$, \Cref{T:graph} shows that $\Omega$ is locally hyperconvex along its graph if and only if $F$ is continuous on $D$. Via the exponential covering, this yields the familiar characterization of hyperconvexity of bounded pseudoconvex complete Hartogs domains in terms of hyperconvexity of the base and continuity of the fiber radius (see Proposition 3.8 in \cite{JPZ00} and Proposition 1.6.36 in \cite{Chen26}).
\end{rmks_plain}

\end{document}